\documentclass[11pt,a4paper]{article}
\usepackage[T1]{fontenc}
\usepackage{amsmath,amssymb,amsthm,mathtools}
\usepackage[margin=1.1in]{geometry}
\usepackage{tikz}
\usepackage[hidelinks]{hyperref}
\newtheorem{theorem}{Theorem}[section]
\newtheorem{proposition}[theorem]{Proposition}
\newtheorem{lemma}[theorem]{Lemma}
\newtheorem{corollary}[theorem]{Corollary}
\theoremstyle{definition}
\newtheorem{example}[theorem]{Example}
\theoremstyle{remark}
\newtheorem{remark}[theorem]{Remark}
\newtheorem*{unnumberedremark}{Remark}
\newcommand{\D}{\mathbb D}
\newcommand{\C}{\mathbb C}
\newcommand{\norm}[1]{\left\lVert #1\right\rVert}
\newcommand{\op}[2][q]{\left\lVert #2\right\rVert_{\mathcal L(A^{#1})}}
\newcommand{\dd}{\,\mathrm d}
\newcommand{\SOT}{\mathrm{SOT}}
\title{Norm Estimates and Strong Operator Convergence of Hadamard Convolution Operators on Bergman Spaces}
\author{Zuoling Liu\thanks{This work was supported by the Talent Recruitment Project of Jiaying University (Grant No. 131/324E1512) and the Internal Research Project of Jiaying University (Grant No. 131/325E0303).}\\[3pt]
\small Department of Mathematics, Jiaying University\\
\small Meizhou, Guangdong 514015, China\\
\small \href{mailto:zlliustu@163.com}{\texttt{zlliustu@163.com}}}
\date{}
\begin{document}
\maketitle
\begin{abstract}
We study Hadamard convolution operators on the Bergman spaces $A^q$, $1\le q<\infty$. A reverse norm inequality posed by Karapetrovi\'c and Mashreghi (2020) fails even for polynomial symbols, and the two hypotheses of their approximation theorem for the identity cannot hold simultaneously. In contrast to the classical diagonal norm formula on $A^2$, for every $q\ne2$ in this range we construct bounded multipliers with identical coefficient moduli but different operator norms. A common perturbation expansion also gives an explicit criterion for the noncontractivity of Taylor partial sums, including the degree-one case. Across the full Bergman scale, the supremum of the multiplier norms and their limit as $q\to\infty$ both coincide with the endpoint multiplier norm, which is the classical Cauchy-transform norm. A strong operator convergence criterion is obtained in terms of uniform operator norm bounds and coefficientwise convergence. Finite-rank Fej\'er approximants recover operator norms and characterize compactness. For multipliers bounded uniformly over all exponents, the best uniform polynomial-symbol approximation error and the limiting uniform Fej\'er error are exactly the total variation and twice the total variation of the singular part of a representing measure, respectively.
\end{abstract}


\section{Introduction}
The Hadamard product of holomorphic functions, defined by multiplying their Taylor coefficients term by term, provides a natural framework for studying coefficient multipliers and integral-mean inequalities. For the theory of coefficient multipliers in Hardy and Bergman-type spaces, see \cite{BP2011,BRV1999,JVA2016,MZ1995,V1994}; applications of Hadamard products to $Q_p$ and $Q_K$ spaces may be found in \cite{P2005,WZ2008}. Here we focus on the norm structure and approximation properties of Hadamard convolution operators on classical Bergman spaces.

Let
\[
\D=\{z\in\C:|z|<1\},\qquad
\overline{\D}=\{z\in\C:|z|\le1\},
\]
let $\mathbb T=\{z\in\C:|z|=1\}$ denote the unit circle, and let $H(\D)$ be the space of holomorphic functions on $\D$, equipped with the compact-open topology. We use normalized area measure
\[
\dd\sigma(z)=\frac1\pi\dd x\dd y
=\frac1\pi r\dd r\dd\theta,
\qquad z=x+iy=re^{i\theta}.
\]
For $0<p<\infty$, the Bergman space $A^p=A^p(\D)$ consists of those $g\in H(\D)$
for which
\[
\norm{g}_{A^p}=\left(\int_{\D}|g(z)|^p\dd\sigma(z)\right)^{1/p}<\infty .
\]
For later use, we extend this notation to every $g\in H(\D)$ by setting
$\norm{g}_{A^p}=+\infty$ when $g\notin A^p$. For $1\le p<\infty$,
$\norm{\cdot}_{A^p}$ is a norm and $A^p$ is a Banach space; for $0<p<1$,
it is a quasi-norm and $A^p$ is a quasi-Banach space. Analytic polynomials
are dense in $A^p$ for every $0<p<\infty$. We refer to \cite{DS2004,HKZ2000}
for these standard facts and for the general theory of Bergman spaces. For $0<p<\infty$, the classical Hardy space $H^p=H^p(\D)$ consists of all $h\in H(\D)$ such that
\[
\norm{h}_{H^p}=\sup_{0\le r<1}
\left(\frac1{2\pi}\int_0^{2\pi}|h(re^{i\theta})|^p\dd\theta\right)^{1/p}<\infty.
\]
We also use the endpoint Hardy space
\[
H^\infty=\{h\in H(\D):\norm{h}_\infty=\sup_{z\in\D}|h(z)|<\infty\},
\]
with its supremum norm. Throughout this paper, the exponent $q$ satisfies $1\le q<\infty$. This is the range of the norm estimate and approximation theorem of Karapetrovi\'c and Mashreghi \cite{KM2020} considered below. Several of our norm estimates rely on Minkowski's integral inequality and thus do not extend directly to the quasi-Banach range $0<q<1$.

Given $f,g\in H(\D)$ with Taylor expansions
\[
f(z)=\sum_{n=0}^{\infty}a_nz^n,\qquad
g(z)=\sum_{n=0}^{\infty}b_nz^n,
\]
their Hadamard convolution (or Hadamard product) is defined by
\[
(f*g)(z)=\sum_{n=0}^{\infty}a_nb_nz^n.
\]
Since both $f$ and $g$ are holomorphic on $\D$, the Cauchy--Hadamard formula gives
\[
\limsup_{n\to\infty}|a_nb_n|^{1/n}
\le\left(\limsup_{n\to\infty}|a_n|^{1/n}\right)
\left(\limsup_{n\to\infty}|b_n|^{1/n}\right)\le1.
\]
Thus the defining series has radius of convergence at least one, converges locally uniformly on $\D$, and defines a function in $H(\D)$.

For $f\in H(\D)$, define the linear operator $T_f$ on $H(\D)$ by $T_fg=f*g$. This operator is continuous for the compact-open topology. Indeed, for $0<r<1$, choose $\sqrt r<R<1$ and write $M_R(h)=\max_{|z|=R}|h(z)|$ for $h\in H(\D)$. Cauchy's coefficient estimates give
\[
|a_n|\le M_R(f)R^{-n},\qquad |b_n|\le M_R(g)R^{-n}.
\]
Consequently,
\[
\begin{aligned}
\sup_{|z|\le r}|(T_fg)(z)|
\le \sum_{n=0}^\infty |a_nb_n|r^n\le M_R(f)M_R(g)\sum_{n=0}^\infty (r/R^2)^n
=\frac{M_R(f)M_R(g)}{1-r/R^2}.
\end{aligned}
\]
This establishes continuity for each fixed $f$. For $0<p<\infty$, let $\mathcal L(A^p)$ denote
the space of bounded linear operators on $A^p$.
For $T\in\mathcal L(A^p)$, its operator norm is defined by
\[
\norm{T}_{\mathcal L(A^p)}
=\sup_{\substack{g\in A^p\\
		\norm{g}_{A^p}\le1}}\norm{Tg}_{A^p}.
\]
The identity operator on $A^p$ is denoted by $I$. For $f\in H(\D)$, we use the extended coefficient-multiplier norms
\[
N_q(f)=\begin{cases}
\op{T_f},&T_f\in\mathcal L(A^q),\\
+\infty,&\text{otherwise},
\end{cases}
\qquad 1\le q<\infty,
\]
and set $N_\infty(f)=\norm{T_f}_{\mathcal L(H^\infty)}$ if $T_f$ is bounded on $H^\infty$, and $N_\infty(f)=+\infty$ otherwise.

We also use the classical Cauchy-transform space $\mathcal K$ (see \cite{CMR2006}).
For $f\in H(\D)$, let $\mathcal M(f)$ be the set of all finite complex Borel measures $\mu$ on $\mathbb T$ satisfying
\begin{equation}\label{eq:cauchy-measure}
f(z)=\int_{\mathbb T}\frac{1}{1-\xi z}\dd\mu(\xi),\qquad z\in\D.
\end{equation}
The Cauchy-transform space is $\mathcal K=\{f\in H(\D):\mathcal M(f)\ne\varnothing\}$, with norm
\[
\norm{f}_{\mathcal K}=\inf_{\mu\in\mathcal M(f)}|\mu|(\mathbb T),
\]
where $|\mu|(\mathbb T)$ denotes the total variation of $\mu$. We set $\norm{f}_{\mathcal K}=+\infty$ for $f\notin\mathcal K$. Our kernel convention is equivalent to the usual kernel $(1-\overline{\xi}z)^{-1}$ by pushing the measure forward under $\xi\mapsto\overline\xi$.

A natural point of departure is the classical Hardy space inequality
\[
\norm{f*g}_{H^q}\le\norm{f}_{H^1}\norm{g}_{H^q},
\qquad f\in H^1,\quad g\in H^q,\quad 1\le q<\infty.
\]
Related integral-mean estimates for $H^p$, $0<p\le1$, were obtained by Pavlovi\'c \cite{P1988}. For related developments on volume integral means of holomorphic functions, see Xiao and Zhu \cite{XZ2011}. Norm estimates for Hadamard product operators in Hardy and Bergman spaces were also studied by Tovstolis \cite{T2014}. The passage from Hardy to Bergman spaces is not straightforward: replacing $H^1$ and $H^q$ by $A^1$ and $A^q$ in the displayed inequality gives a statement that is false in general; see \cite[Section~2.1]{KM2020}.

To address this obstruction, Karapetrovi\'c and Mashreghi \cite[Theorem~2.1]{KM2020} incorporated fractional derivatives into their integral-mean estimates. In their notation, the Hardy--Littlewood derivative of order one (not the ordinary derivative $f'$) is
\[
D^1f(z)=(zf(z))'=\sum_{n=0}^{\infty}(n+1)a_nz^n.
\]
In particular, their Corollary~2.5 (see also \cite[Eq.~(2.7)]{KM2020}) states that, for $1\le q<\infty$, the condition $D^1f\in A^1$ implies that $T_f\in\mathcal L(A^q)$ and
\begin{equation}\label{eq:upper}
\op{T_f}\le\norm{D^1f}_{A^1}.
\end{equation}
Estimate \eqref{eq:upper} also follows from the Young-type
inequality for Hadamard--Bergman convolution operators
established by Karapetyants and Samko
\cite[Theorem~5.1]{KS2020}.
Recent developments concerning weighted and more general
Hadamard--Bergman operators can be found in
\cite{KLM2025,KMo2026,KR2026}.

Related estimates involving fractional derivatives in weighted Bergman spaces were obtained by Karapetrovi\'c and Mashreghi \cite{KM2021}. In the Fock-space setting, the same authors studied Gaussian integral means of Hadamard products involving a suitable auxiliary factor \cite{KM2022}. More recently, Zhang, Liu and Ponnusamy \cite{ZLP2025} established related Hadamard--Bergman convolution estimates in analytic Besov spaces.

In Section~6 of \cite{KM2020}, the authors asked for the exact value of $\op{T_f}$ and whether there exists a constant $C_q>0$, independent of $f$, such that
\begin{equation}\label{eq:reverse}
\op{T_f}\ge C_q\norm{D^1f}_{A^1}
\qquad(D^1f\in A^1).
\end{equation}
They also noted, conditionally on the existence of such a lower bound, that their approximation theorem \cite[Theorem~5.1]{KM2020} would be reversible. That theorem asserts strong convergence of $T_{f_m}$ to $I$ under the assumptions
\begin{equation}\label{eq:KMhyp}
\sup_m\norm{D^1f_m}_{A^1}<\infty,
\qquad a_{m,n}\longrightarrow1\quad(n\ge0),
\end{equation}
where $a_{m,n}$ is the $n$th Taylor coefficient of $f_m$.

The present paper addresses these questions and develops the connection between endpoint multiplier norms and approximation across the Bergman scale. Our main results are summarized as follows.

\emph{Reverse estimates and strong operator convergence.} We prove that \eqref{eq:reverse} fails for every $1\le q<\infty$, even when the symbol is a polynomial (Theorems~\ref{thm:reverse} and~\ref{thm:fejer}), whereas the known upper estimate \eqref{eq:upper} is sharp. In particular, the finite-rank Fej\'er approximants $T_{p_m}$ of the identity have norm one, while $\norm{D^1p_m}_{A^1}\to\infty$. More generally, coefficientwise convergence of symbols $f_m$ to $(1-z)^{-1}$ necessarily forces $\norm{D^1f_m}_{A^1}\to\infty$ (Corollary~\ref{cor:divergence}). Thus the two assumptions in \eqref{eq:KMhyp} cannot hold simultaneously; replacing the derivative bound by uniform boundedness of the operator norms leads to a necessary and sufficient strong convergence criterion.

\emph{Operator norms at fixed exponents and across the Bergman scale.}
On $A^2$, the standard diagonal-operator argument gives the exact norm formula $N_2(f)=\sup_n|a_n|$. For every $1\le q<\infty$, $q\ne2$, we show that this formula fails for the fixed quadratic symbol $f(z)=1+z-z^2$. Moreover, the entire sequence of Taylor coefficient moduli is insufficient to determine the operator norm (Theorem~\ref{thm:nonhilbert} and the subsequent remark). The same perturbation expansion provides a direct proof of the noncontractivity of Taylor partial sum projections (Theorem~\ref{thm:partial-sums}), a special case of the known result on idempotent coefficient multipliers \cite[Proposition~2.7]{FGL2025}. In particular, $f(z)=1+z$ is a polynomial counterexample of minimal degree to the coefficient supremum formula. Across the Bergman scale, however, Theorem~\ref{thm:uniform-exponents} establishes the exact identity
\[
\sup_{1\le q<\infty}N_q(f)
=\lim_{q\to\infty}N_q(f)
=N_\infty(f)
=\norm{f}_{\mathcal K},
\]
in the extended nonnegative real numbers. The last equality is based on classical disk-algebra duality \cite[Theorem~4.2.2]{CMR2006}. Consequently, uniform boundedness along any sequence of exponents tending to infinity implies uniform boundedness across the entire Bergman scale.

\emph{Approximation at fixed exponents and across the Bergman scale.}
For every $1\le q<\infty$, we characterize strong operator convergence in terms of uniform boundedness of the operator norms and coefficientwise convergence of the symbols (Theorem~\ref{thm:sot}). We further show that finite-rank Fej\'er approximants characterize boundedness, recover the exact operator norm, and characterize compactness through convergence in the operator norm (Theorem~\ref{thm:finite-rank-norm} and Corollary~\ref{cor:compact-fejer}). Combining the endpoint identity with the classical decomposition and Ces\`aro approximation theory of Cauchy transforms \cite[Propositions~4.1.20 and~4.1.21 and Remark~4.2.9]{CMR2006}, we establish two exact approximation formulas for $f\in\mathcal K$:
\[
\inf_{P\in\C[z]}\sup_{1\le q<\infty}N_q(f-P)
=|\mu_s|(\mathbb T),
\]
and
\[
\lim_{m\to\infty}\sup_{1\le q<\infty}N_q(f-f_m)
=2|\mu_s|(\mathbb T),
\]
where $\mu_s$ is the singular part (relative to arc length measure) of any representing measure of $f$ and $f_m$ denotes the $m$th Fej\'er mean of $f$ (Theorem~\ref{thm:uniform-approximation}). Consequently, approximation by polynomial-symbol multipliers uniformly across the Bergman scale is equivalent to uniform Fej\'er approximation and occurs precisely when $f$ admits an absolutely continuous representing measure.

\section{Failure of the reverse norm inequality}
We first establish a basic norm identity for dilation
operators on Bergman spaces.
\begin{lemma}\label{lem:contraction}
	Let $0<p<\infty$ and $\xi\in\overline{\D}$.
	Define
	\[
	(R_\xi g)(z)=g(\xi z),\qquad z\in\D.
	\]
	Then $R_\xi$ is a bounded linear operator on $A^p$ and
	\[
	\norm{R_\xi}_{\mathcal L(A^p)}=1.
	\]
\end{lemma}

\begin{proof}
	For $g\in A^p$ and $0\le r<1$, put
	\[
	M_p(r,g)=
	\left(\frac1{2\pi}\int_0^{2\pi}
	|g(re^{i\theta})|^p\dd\theta\right)^{1/p}.
	\]
	By subharmonicity of $|g|^p$, the function
	$M_p(r,g)$ is nondecreasing on $[0,1)$.
	Rotational invariance and polar integration give
	\[
	\norm{R_\xi g}_{A^p}^p
	=2\int_0^1 M_p(|\xi|r,g)^p r\dd r
	\le 2\int_0^1 M_p(r,g)^p r\dd r
	=\norm{g}_{A^p}^p.
	\]
	Hence $R_\xi$ is bounded on $A^p$ with
	$\norm{R_\xi}_{\mathcal L(A^p)}\le1$.
	Since $R_\xi 1=1$, the reverse inequality follows
	immediately.
\end{proof}

We next recall the integral representation underlying
\eqref{eq:upper} (cf. \cite[Lemma~3.2]{KM2020})
and clarify its relation to Hadamard--Bergman convolution.
Let $f,g\in H(\D)$ have Taylor coefficients $a_n$ and $b_n$,
respectively. For $0<r<1$ and $z\in\D$, the uniform
convergence of the relevant power series on $|w|\le r$
and the orthogonality of the monomials give
\[
\begin{aligned}
	\int_{|w|<r}D^1f(w)g(\overline w z)\dd\sigma(w)
	&=2\sum_{n=0}^{\infty}(n+1)a_nb_nz^n
	\int_0^r t^{2n+1}\dd t\\
	&=\sum_{n=0}^{\infty}a_nb_nz^nr^{2n+2}\\
	&=r^2(T_fg)(r^2z).
\end{aligned}
\]
Letting $r\to1^-$, we obtain the radial integral representation
\begin{equation}\label{eq:radial-integral}
	(T_fg)(z)=\lim_{r\to1^-}
	\int_{|w|<r}D^1f(w)g(\overline w z)\dd\sigma(w),
\end{equation}
where the convergence is locally uniform in $\D$.
This representation holds for all $f,g\in H(\D)$,
without any integrability assumption on $D^1f$.
For a holomorphic kernel $h(z)=\sum_{n\ge0}d_nz^n$,
the Hadamard--Bergman convolution operator introduced
by Karapetyants and Samko
\cite[Theorem~3.1, Corollary~3.2 and Theorem~3.9]{KS2020}
takes the form
\begin{equation}\label{eq:HB-kernel}
	\begin{aligned}
		(\mathcal B_hg)(z)
		&=\lim_{r\to1^-}\int_{|w|<r}
		h(w)g(\overline w z)\dd\sigma(w)\\
		&=\sum_{n=0}^{\infty}\frac{d_nb_n}{n+1}z^n.
	\end{aligned}
\end{equation}
Setting $D^{-1}h(z)=\int_0^1h(tz)\dd t$, we obtain
\begin{equation}\label{eq:HB-correspondence}
	T_f=\mathcal B_{D^1f},\qquad
	\mathcal B_h=T_{D^{-1}h}.
\end{equation}
Thus, for holomorphic kernels, Hadamard--Bergman
convolution operators and Hadamard coefficient
multipliers are equivalent under the correspondence
$h=D^1f$.

If $D^1f\in A^1$, then for each fixed $z\in\D$,
\[
|D^1f(w)g(\overline w z)|
\le |D^1f(w)|\max_{|u|\le|z|}|g(u)|,
\]
where the right-hand side is integrable with respect
to $\dd\sigma(w)$. The dominated convergence theorem
therefore gives the absolutely convergent representation
\begin{equation}\label{eq:integral}
	(T_fg)(z)=\int_{\D}D^1f(w)g(\overline w z)\dd\sigma(w).
\end{equation}
In particular, taking $g(z)=z^n$ gives
\begin{equation}\label{eq:coefficient-integral}
	a_n=\int_{\D}D^1f(w)\overline w^{\,n}\dd\sigma(w),
	\qquad n\ge0.
\end{equation}

For $1\le q<\infty$ and $g\in A^q$,
Minkowski's integral inequality and
Lemma~\ref{lem:contraction} give
\[
\begin{aligned}
	\norm{T_fg}_{A^q}
	&\le\int_{\D}|D^1f(w)|
	\norm{R_{\overline w}g}_{A^q}\dd\sigma(w)\le\norm{D^1f}_{A^1}\norm{g}_{A^q},
\end{aligned}
\]
which recovers the known estimate \eqref{eq:upper}.

The constant $1$ in \eqref{eq:upper} is sharp.
Indeed, for $f\equiv1$, we have $D^1f\equiv1$
and $T_f=R_0$, so
\[
\op{T_f}=\norm{D^1f}_{A^1}=1.
\]
The condition $D^1f\in A^1$ is sufficient but not
necessary for the boundedness of $T_f$, as shown
by the identity symbol $f(z)=(1-z)^{-1}$
(see \eqref{eq:divergent}).
We next show that the reverse inequality
\eqref{eq:reverse} fails.

\begin{theorem}\label{thm:reverse}
	For every $1\le q<\infty$,
	\[
	\inf_{\substack{f\in H(\D),\ f\ne0\\D^1f\in A^1}}
	\frac{\op{T_f}}{\norm{D^1f}_{A^1}}=0.
	\]
	More precisely, for $0<t<1$ and $f_t(z)=(1-tz)^{-1}$,
	\begin{equation}\label{eq:dilation-norm}
		\op{T_{f_t}}=1,\qquad
		\norm{D^1f_t}_{A^1}=\frac{-\log(1-t^2)}{t^2}.
	\end{equation}
\end{theorem}

\begin{proof}
	Since $f_t(z)=\sum_{n=0}^{\infty}t^nz^n$,
	we have $T_{f_t}=R_t$.
	Lemma~\ref{lem:contraction} gives the first identity
	in \eqref{eq:dilation-norm}. Moreover,
	\[
	D^1f_t(z)=\left(\frac{z}{1-tz}\right)'
	=\frac1{(1-tz)^2}.
	\]
	For $0\le u<1$, the geometric series
	$\sum_{n=0}^{\infty}u^ne^{in\theta}$
	converges uniformly in $\theta$.
	By orthogonality of the exponentials, we obtain
	\begin{equation}\label{eq:circle-integral}
		\begin{aligned}
			\frac1{2\pi}\int_0^{2\pi}
			\frac{\dd\theta}{|1-ue^{i\theta}|^2}
			&=\frac1{2\pi}\int_0^{2\pi}
			\left|\sum_{n=0}^\infty u^ne^{in\theta}\right|^2
			\dd\theta\\
			&=\sum_{n=0}^\infty u^{2n}
			=\frac1{1-u^2}.
		\end{aligned}
	\end{equation}
	Consequently,
	\[
	\begin{aligned}
		\norm{D^1f_t}_{A^1}
		&=\frac1\pi\int_0^1\int_0^{2\pi}
		\frac{r\dd\theta\dd r}{|1-tre^{i\theta}|^2}\\
		&=2\int_0^1\frac{r\dd r}{1-t^2r^2}\\
		&=-\frac{\log(1-t^2)}{t^2}.
	\end{aligned}
	\]
	Thus $D^1f_t\in A^1$ for every $0<t<1$, and
	\[
	\frac{\op{T_{f_t}}}{\norm{D^1f_t}_{A^1}}
	=\frac{t^2}{-\log(1-t^2)}
	\longrightarrow0
	\qquad(t\to1^-).
	\]
	Since all the quotients in the infimum are nonnegative,
	the proof is complete. 
\end{proof}Note that the family of counterexamples $f_t$ is
independent of $q$.

The reverse inequality fails even for polynomial symbols,
as the following finite-rank counterexamples show. Throughout, $\C[z]$ denotes the set of analytic polynomials with
complex coefficients.

\begin{theorem}\label{thm:fejer}
	For each integer $m\ge0$, define the polynomial
	\begin{equation}\label{eq:fejer}
		p_m(z)=\sum_{n=0}^m
		\left(1-\frac{n}{m+1}\right)z^n.
	\end{equation}
	For every $1\le q<\infty$ and every $m\ge0$,
	the operator $T_{p_m}$ on $A^q$ has rank $m+1$
	and satisfies $\op{T_{p_m}}=1$. Moreover,
	\[
	\lim_{m\to\infty}\norm{D^1p_m}_{A^1}=+\infty.
	\]
	Consequently, for every $1\le q<\infty$,
	\[
	\inf_{\substack{P\in\mathbb C[z]\\P\ne0}}
	\frac{\op{T_P}}{\norm{D^1P}_{A^1}}=0.
	\]
\end{theorem}

\begin{proof}
	Let
	\[
	K_m(\theta)
	=\frac1{m+1}\left|\sum_{j=0}^m e^{ij\theta}\right|^2
	=\sum_{n=-m}^m
	\left(1-\frac{|n|}{m+1}\right)e^{in\theta}
	\]
	be the Fej\'er kernel. The first expression shows that
	$K_m(\theta)\ge0$, while the second gives, by orthogonality,
	for every integer $n\ge0$,
	\begin{equation}\label{eq:fejer-moments}
		\frac1{2\pi}\int_0^{2\pi}
		K_m(\theta)e^{in\theta}\dd\theta
		=\begin{cases}
			1-\dfrac{n}{m+1},&0\le n\le m,\\[3pt]
			0,&n>m.
		\end{cases}
	\end{equation}
	In particular,
	\[
	\frac1{2\pi}\int_0^{2\pi}K_m(\theta)\dd\theta=1.
	\]
	For $g(z)=\sum_{n=0}^\infty b_nz^n\in A^q$,
	the series expansion of $g(e^{i\theta}z)$ converges
	uniformly in $\theta$ for each fixed $z\in\D$.
	Termwise integration using \eqref{eq:fejer-moments}
	therefore gives
	\[
	\begin{aligned}
		\frac1{2\pi}\int_0^{2\pi}
		K_m(\theta)g(e^{i\theta}z)\dd\theta
		&=\sum_{n=0}^m
		\left(1-\frac{n}{m+1}\right)b_nz^n\\
		&=(T_{p_m}g)(z).
	\end{aligned}
	\]
	By Minkowski's integral inequality, nonnegativity of
	$K_m$, and rotational invariance of the Bergman norm,
	\[
	\begin{aligned}
		\norm{T_{p_m}g}_{A^q}
		&\le\frac1{2\pi}\int_0^{2\pi}
		K_m(\theta)
		\norm{R_{e^{i\theta}}g}_{A^q}\dd\theta\\
		&=\norm{g}_{A^q}.
	\end{aligned}
	\]
	Since $T_{p_m}1=1$, we conclude that $\op{T_{p_m}}=1$.
	
	By the coefficient formula,
	\[
	\operatorname{Ran}(T_{p_m})
	\subseteq\operatorname{span}\{1,z,\ldots,z^m\}.
	\]
	Conversely, for $0\le n\le m$,
	\[
	T_{p_m}(z^n)
	=\left(1-\frac{n}{m+1}\right)z^n,
	\]
	where the scalar factor is nonzero. Hence
	\[
	\operatorname{Ran}(T_{p_m})
	=\operatorname{span}\{1,z,\ldots,z^m\},
	\]
	and $T_{p_m}$ has rank $m+1$.
	
	For any fixed $0<r<1$, the terms in the series
	expansion of $D^1p_m$ are bounded in modulus by
	$(n+1)r^n$ on $|z|\le r$, with coefficients beyond
	degree $m$ understood to be zero.
	Since $\sum_{n=0}^{\infty}(n+1)r^n<\infty$,
	dominated convergence for series gives
	\[
	D^1p_m(z)\longrightarrow
	\sum_{n=0}^{\infty}(n+1)z^n
	=\frac1{(1-z)^2}
	\]
	locally uniformly in $\D$.
	The limit function does not belong to $A^1$,
	since Tonelli's theorem and \eqref{eq:circle-integral}
	yield
	\begin{equation}\label{eq:divergent}
		\int_{\D}\frac{\dd\sigma(z)}{|1-z|^2}
		=2\int_0^1\frac{r\dd r}{1-r^2}
		=+\infty.
	\end{equation}
	By Fatou's lemma,
	\[
	\begin{aligned}
		\liminf_{m\to\infty}\norm{D^1p_m}_{A^1}
		&\ge\int_{\D}
		\liminf_{m\to\infty}|D^1p_m(z)|\dd\sigma(z)\\
		&=\int_{\D}\frac{\dd\sigma(z)}{|1-z|^2}\\
		&=+\infty.
	\end{aligned}
	\]
	Consequently,
	\[
	\frac{\op{T_{p_m}}}{\norm{D^1p_m}_{A^1}}
	=\frac1{\norm{D^1p_m}_{A^1}}
	\longrightarrow0
	\qquad(m\to\infty).
	\]
	This proves the asserted infimum identity.
\end{proof}

\section{Operator norm estimates and exact formulas}

On the Hilbert space $A^2$, the orthogonality of the
monomials gives an exact formula for the operator norm.
For $q\ne2$, the supremum of the Taylor coefficient
moduli remains a lower bound but does not, in general,
determine the operator norm. We then obtain an exact
norm identity across the Bergman scale by relating
Hadamard multipliers to Cauchy transforms.
\begin{proposition}\label{prop:coefficient}
	Let $1\le q<\infty$ and let
	$f(z)=\sum_{n\ge0}a_nz^n\in H(\D)$.
	If $T_f\in\mathcal L(A^q)$, then
	\begin{equation}\label{eq:coefficient}
		\sup_{n\ge0}|a_n|\le\op{T_f}.
	\end{equation}
	In particular, if $D^1f\in A^1$, then
	\begin{equation}\label{eq:two-sided}
		\sup_{n\ge0}|a_n|
		\le\op{T_f}
		\le\norm{D^1f}_{A^1}.
	\end{equation}
\end{proposition}

\begin{proof}
	For each integer $n\ge0$, polar integration gives
	\[
	\norm{z^n}_{A^q}^q
	=\int_{\D}|z|^{nq}\dd\sigma(z)
	=2\int_0^1r^{nq+1}\dd r
	=\frac{2}{nq+2}.
	\]
	In particular, $z^n\in A^q$ and $\norm{z^n}_{A^q}>0$.
	Since $T_f(z^n)=a_nz^n$, we have
	\[
	\begin{aligned}
		\op{T_f}
		&\ge\frac{\norm{T_f(z^n)}_{A^q}}
		{\norm{z^n}_{A^q}}\\
		&=\frac{|a_n|\norm{z^n}_{A^q}}
		{\norm{z^n}_{A^q}}\\
		&=|a_n|.
	\end{aligned}
	\]
	Taking the supremum over $n\ge0$ proves
	\eqref{eq:coefficient}.
	
	If $D^1f\in A^1$, then \eqref{eq:upper} ensures
	that $T_f\in\mathcal L(A^q)$.
	Combining \eqref{eq:coefficient} with \eqref{eq:upper}
	gives \eqref{eq:two-sided}.
\end{proof}

In the Hilbert space setting, the lower bound in
\eqref{eq:coefficient} becomes an equality.

\begin{theorem}\label{thm:hilbert}
	Let $f\in H(\D)$ have Taylor coefficients $a_n$.
	Then $T_f$ is bounded on $A^2$ if and only if
	$\sup_{n\ge0}|a_n|<\infty$. In that case,
	\[
	\op[2]{T_f}=\sup_{n\ge0}|a_n|.
	\]
\end{theorem}

\begin{proof}
	Let $g(z)=\sum_{n\ge0}b_nz^n\in H(\D)$.
	For each $0\le r<1$, Parseval's identity gives
	\[
	\frac1{2\pi}\int_0^{2\pi}
	|g(re^{i\theta})|^2\dd\theta
	=\sum_{n=0}^\infty |b_n|^2r^{2n}.
	\]
	By polar integration and Tonelli's theorem,
	with infinite values allowed,
	\begin{equation}\label{eq:A2}
		\begin{aligned}
			\norm{g}_{A^2}^2
			=2\int_0^1\sum_{n=0}^\infty
			|b_n|^2r^{2n+1}\dd r
			=2\sum_{n=0}^\infty |b_n|^2
			\int_0^1r^{2n+1}\dd r=\sum_{n=0}^{\infty}\frac{|b_n|^2}{n+1}.
		\end{aligned}
	\end{equation}
	If $M_f=\sup_{n\ge0}|a_n|<\infty$,
	then for every $g\in A^2$,
	\[
	\begin{aligned}
		\norm{T_fg}_{A^2}^2
		=\sum_{n=0}^{\infty}\frac{|a_nb_n|^2}{n+1}
		\le M_f^2\sum_{n=0}^{\infty}\frac{|b_n|^2}{n+1}
		=M_f^2\norm{g}_{A^2}^2.
	\end{aligned}
	\]
	Thus $T_f$ is bounded on $A^2$ and
	$\op[2]{T_f}\le M_f$.
	
	Conversely, if $T_f$ is bounded on $A^2$,
	Proposition~\ref{prop:coefficient} gives
	\[
	M_f\le\op[2]{T_f}<\infty.
	\]
	Combining the two inequalities yields the desired
	norm identity.
\end{proof}

The following theorem shows that the exact norm formula
in Theorem~\ref{thm:hilbert} fails for a single quadratic
symbol at every non-Hilbert exponent in $[1,\infty)$.

\begin{theorem}\label{thm:nonhilbert}
	Let $f(z)=1+z-z^2=\sum_{n\ge0}a_nz^n$.
	For every $q\in[1,\infty)\setminus\{2\}$,
	\[
	\op{T_f}>1=\sup_{n\ge0}|a_n|.
	\]
\end{theorem}

\begin{proof}
	Fix $q\in[1,\infty)\setminus\{2\}$ and set $s=q/2$.
	Since $f$ is a polynomial, $T_f$ is bounded by
	\eqref{eq:upper}.
	
	We first establish a perturbation formula that will
	also be used in the proof of
	Theorem~\ref{thm:partial-sums}.
	For $d\in\mathbb R$ and an integer $N\ge1$, put
	\[
	P_d(w)=1+w+dw^2,\qquad
	G_{\varepsilon,d,N}(z)=P_d(\varepsilon z^N).
	\]
	Since $P_d(0)=1$, there exists $\rho_d>0$ such that
	$P_d$ has no zeros in $|w|<\rho_d$.
	On this disk, let $L_d$ be the analytic logarithm of
	$P_d$ normalized by $L_d(0)=0$, and set
	$F_d=\exp(sL_d)$.
	
	Fix $0<r_d<\rho_d$. Since
	\[
	F_d'(w)=sF_d(w)\frac{P_d'(w)}{P_d(w)},
	\]
	and $P_d(0)=P_d'(0)=1$, $P_d''(0)=2d$,
	we obtain
	\[
	F_d(0)=1,\qquad F_d'(0)=s,\qquad
	F_d''(0)=s(s-1)+2sd.
	\]
	Hence
	\[
	F_d(w)
	=1+sw+\left(sd+\frac{s(s-1)}2\right)w^2
	+\sum_{j=3}^{\infty}c_{j,d}w^j.
	\]
	By Cauchy's estimates on $|w|=r_d$, we have
	\[
	|c_{j,d}|\le B_d r_d^{-j},
	\qquad j\ge3,
	\]
	where $B_d=\max_{|w|=r_d}|F_d(w)|$.
	
	For $0<\varepsilon<r_d/2$ and $z\in\overline{\D}$,
	the identity $\exp(L_d)=P_d$ gives
	\[
	|F_d(\varepsilon z^N)|^2
	=|P_d(\varepsilon z^N)|^{2s}
	=|G_{\varepsilon,d,N}(z)|^q.
	\]
	By \eqref{eq:A2} and the orthogonality of the
	monomials in $A^2$, we obtain
	\[
	\begin{aligned}
		\norm{G_{\varepsilon,d,N}}_{A^q}^q
		&=\norm{F_d(\varepsilon(\cdot)^N)}_{A^2}^2\\
		&=1+\frac{s^2}{N+1}\varepsilon^2\quad+\frac{s^2}{2N+1}
		\left(d+\frac{s-1}{2}\right)^2\varepsilon^4\quad+\sum_{j=3}^{\infty}
		\frac{|c_{j,d}|^2\varepsilon^{2j}}{jN+1}.
	\end{aligned}
	\]
	The last sum satisfies
	\[
	\begin{aligned}
		0\le\sum_{j=3}^{\infty}
		\frac{|c_{j,d}|^2\varepsilon^{2j}}{jN+1}
		\le B_d^2\sum_{j=3}^{\infty}
		(\varepsilon/r_d)^{2j}
		=\frac{B_d^2(\varepsilon/r_d)^6}
		{1-(\varepsilon/r_d)^2}\le\frac{4B_d^2}{3r_d^6}\varepsilon^6.
	\end{aligned}
	\]
	Consequently, as $\varepsilon\to0^+$,
	\begin{equation}\label{eq:quadratic-perturbation}
		\begin{aligned}
			\norm{G_{\varepsilon,d,N}}_{A^q}^q
			=1+\frac{s^2}{N+1}\varepsilon^2\quad+\frac{s^2}{2N+1}
			\left(d+\frac{s-1}{2}\right)^2\varepsilon^4
			+O(\varepsilon^6).
		\end{aligned}
	\end{equation}
	For fixed $q$, the remainder is uniform in $N\ge1$
	and in $d$ ranging over any prescribed finite set.

We now specialize \eqref{eq:quadratic-perturbation}
to $N=1$ and $d=\pm1$.
Set $\rho=(\sqrt5-1)/2$. The zeros of $P_{-1}$ are
\[
-\rho=\frac{1-\sqrt5}{2},\qquad
\rho^{-1}=\frac{1+\sqrt5}{2},
\]
whereas the zeros of $P_1$ are
$(-1\pm i\sqrt3)/2$, both of modulus one.
Thus $|w|<\rho$ is the largest open disk centered
at the origin on which neither polynomial vanishes.
Any common radius $0<r_0<\rho$ may therefore be
used in the preceding Cauchy estimates
(see Figure~\ref{fig:zero-free}).

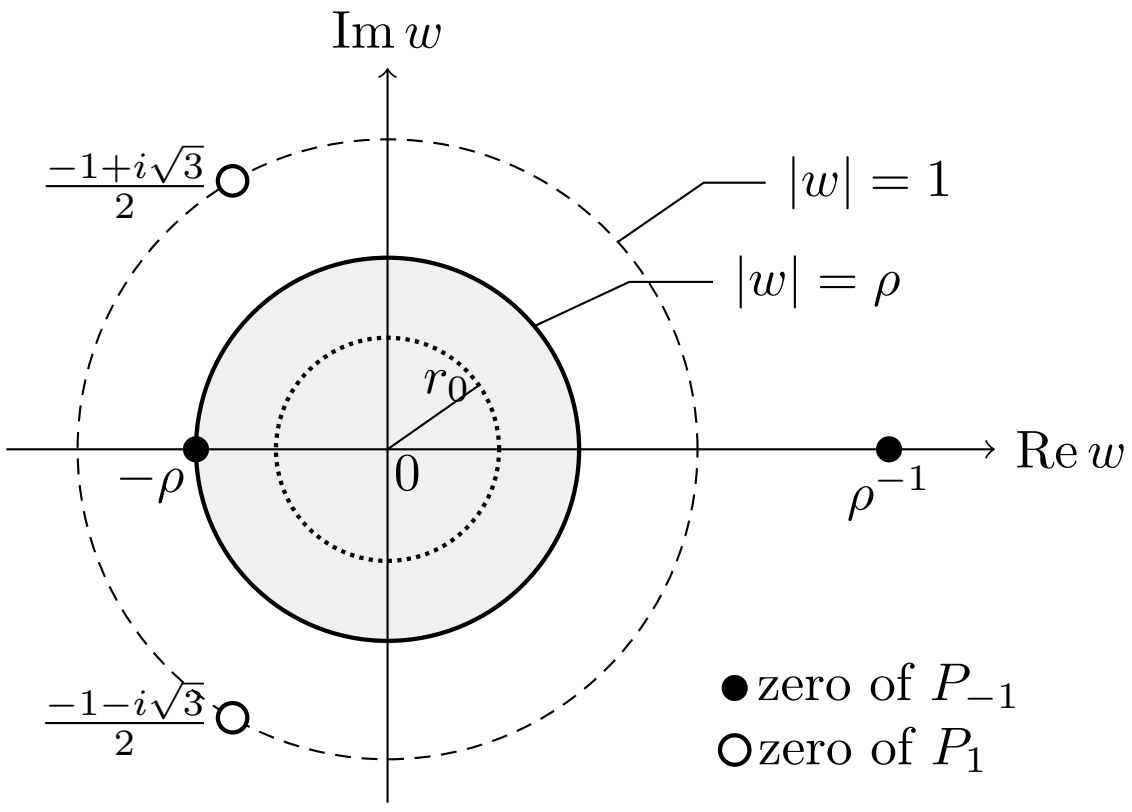
\begin{figure}[htbp]
\centering
\begin{tikzpicture}[scale=2.05, every node/.style={font=\small}]
  \pgfmathsetmacro{\rhoz}{(sqrt(5)-1)/2}
  \pgfmathsetmacro{\rhop}{(sqrt(5)+1)/2}
  \pgfmathsetmacro{\hh}{sqrt(3)/2}
  \fill[black!6] (0,0) circle (\rhoz);
  \draw[densely dashed,thin] (0,0) circle (1);
  \draw[thick] (0,0) circle (\rhoz);
  \draw[densely dotted,thick] (0,0) circle (0.36);
  \draw[->,thin] (-1.23,0)--(1.96,0) node[right] {$\operatorname{Re}w$};
  \draw[->,thin] (0,-1.14)--(0,1.23) node[above] {$\operatorname{Im}w$};
  \node[below right,inner sep=1pt] at (0,0) {$0$};
  \fill (-\rhoz,0) circle (1.2pt);
  \fill (\rhop,0) circle (1.2pt);
  \node[below left,inner sep=2pt] at (-\rhoz,0) {$-\rho$};
  \node[below,inner sep=3pt] at (\rhop,0) {$\rho^{-1}$};
  \draw[thick,fill=white] (-0.5,\hh) circle (1.35pt);
  \draw[thick,fill=white] (-0.5,-\hh) circle (1.35pt);
  \node[left,inner sep=4pt] at (-0.5,\hh) {$\frac{-1+i\sqrt3}{2}$};
  \node[left,inner sep=4pt] at (-0.5,-\hh) {$\frac{-1-i\sqrt3}{2}$};
  \draw[thin] (0,0)--(35:0.36) node[pos=.65,above,inner sep=1pt] {$r_0$};
  \draw[thin] (40:\rhoz)--(0.78,0.54)--(1.05,0.54) node[right] {$|w|=\rho$};
  \draw[thin] (42:1)--(1.02,0.86)--(1.22,0.86) node[right] {$|w|=1$};
  \fill (1.12,-0.77) circle (1.2pt) node[right,inner sep=4pt] {zero of $P_{-1}$};
  \draw[thick,fill=white] (1.12,-0.97) circle (1.35pt) node[right,inner sep=4pt] {zero of $P_1$};
\end{tikzpicture}
\caption{Zeros of $P_{-1}$ and $P_1$ in the $w$-plane. The shaded open disk $|w|<\rho$ is their common zero-free disk, and the dotted circle $|w|=r_0$ lies strictly inside it. The radius $r_0$ is illustrative.}
\label{fig:zero-free}
\end{figure}

Set $\tau=(s-1)/2=(q-2)/4$.
The choice of the input sign is determined by the
comparison between $|\tau+1|$ and $|\tau-1|$.
Since
\[
|\tau+1|^2-|\tau-1|^2=4\tau,
\]
we have $|\tau+1|>|\tau-1|$ when $\tau>0$,
and the reverse inequality when $\tau<0$
(see Figure~\ref{fig:coefficient-distances}).
We therefore choose
\[
\eta_*=-\operatorname{sgn}(s-1).
\]

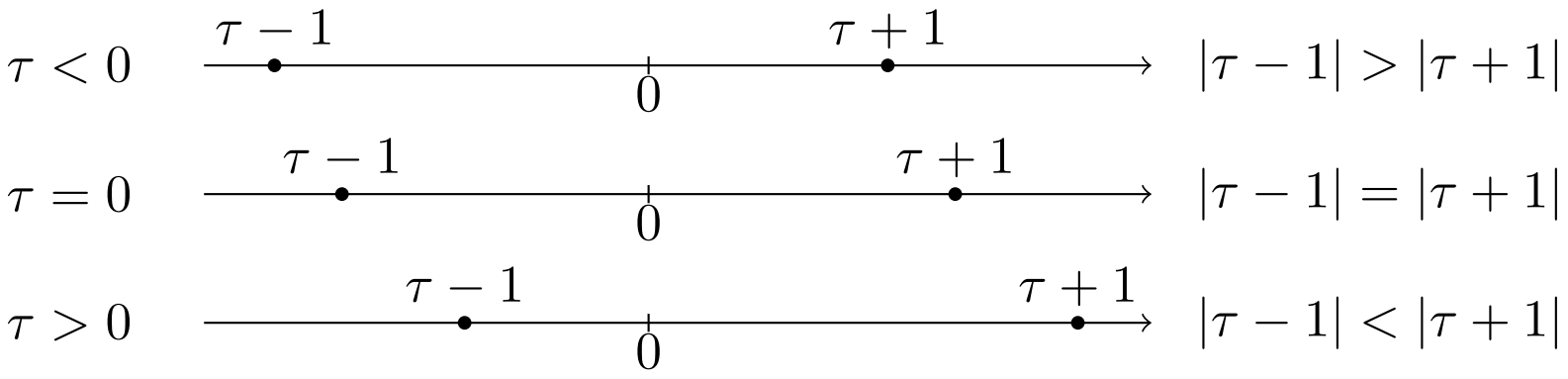
\begin{figure}[htbp]
\centering
\begin{tikzpicture}[x=2.05cm,y=0.86cm,every node/.style={font=\small}]
  \foreach \tauvalue/\yy/\lab in {-0.22/2/{\tau<0},0/1/{\tau=0},0.40/0/{\tau>0}} {
    \node[anchor=east] at (-1.62,\yy) {$\lab$};
    \draw[->,thin] (-1.45,\yy)--(1.64,\yy);
    \draw (0,\yy-0.07)--(0,\yy+0.07);
    \node[below,inner sep=2pt] at (0,\yy) {$0$};
    \fill ({\tauvalue-1},\yy) circle (1.3pt) node[above,inner sep=3pt] {$\tau-1$};
    \fill ({\tauvalue+1},\yy) circle (1.3pt) node[above,inner sep=3pt] {$\tau+1$};
  }
  \node[anchor=west] at (1.72,2) {$|\tau-1|>|\tau+1|$};
  \node[anchor=west] at (1.72,1) {$|\tau-1|=|\tau+1|$};
  \node[anchor=west] at (1.72,0) {$|\tau-1|<|\tau+1|$};
\end{tikzpicture}
\caption{Representative configurations for the second-order coefficients after division by $s$. The distance comparison follows from $|\tau+1|^2-|\tau-1|^2=4\tau$ and remains valid when both points lie on the same side of the origin.}
\label{fig:coefficient-distances}
\end{figure}

With this choice of sign, set
\[
\begin{aligned}
	g_\varepsilon(z)
	&=G_{\varepsilon,\eta_*,1}(z)
	=1+\varepsilon z+\eta_*\varepsilon^2z^2,\\
	(T_fg_\varepsilon)(z)
	&=G_{\varepsilon,-\eta_*,1}(z)
	=1+\varepsilon z-\eta_*\varepsilon^2z^2.
\end{aligned}
\]
Subtracting the corresponding expansions in
\eqref{eq:quadratic-perturbation}, we obtain
\[
\begin{aligned}
	\norm{T_fg_\varepsilon}_{A^q}^q
	-\norm{g_\varepsilon}_{A^q}^q
	&=\frac{s^2}{3}
	\left[(\tau-\eta_*)^2-(\tau+\eta_*)^2\right]
	\varepsilon^4+O(\varepsilon^6)\\
	&=-\frac{4s^2\tau\eta_*}{3}\varepsilon^4
	+O(\varepsilon^6)\\
	&=\frac23s^2|s-1|\varepsilon^4
	+O(\varepsilon^6).
\end{aligned}
\]
Since $s\ne1$, the leading coefficient is strictly
positive. Hence, for each fixed $q\ne2$ and all
sufficiently small positive $\varepsilon$
(depending on $q$),
\[
\norm{T_fg_\varepsilon}_{A^q}^q
>\norm{g_\varepsilon}_{A^q}^q.
\]
Since $g_\varepsilon(0)=1$, we conclude that
\[
\op{T_f}
\ge\frac{\norm{T_fg_\varepsilon}_{A^q}}
{\norm{g_\varepsilon}_{A^q}}
>1.
\]
This completes the proof.
\end{proof}
\begin{unnumberedremark}
	Theorem~\ref{thm:nonhilbert} also shows that, for
	$1\le q<\infty$ with $q\ne2$, the operator norm
	cannot be determined solely by the moduli of
	the Taylor coefficients of the symbol. Indeed, let
	\[
	u(z)=\frac{1}{1-z},\qquad
	v(z)=\frac{1}{1-z}-2z^2.
	\]
	Every Taylor coefficient of $u$ and $v$ has modulus one.
	We have
	\[
	T_u=I,\qquad T_v=I-2T_{z^2}.
	\]
	Since $D^1(z^2)=3z^2\in A^1$, it follows from
	\eqref{eq:upper} that $T_{z^2}$, and hence $T_v$,
	is bounded on every $A^q$ with $1\le q<\infty$.
	
	For each fixed $q\ne2$, choose the polynomial
	$g_\varepsilon$ from the proof of
	Theorem~\ref{thm:nonhilbert}, with $\varepsilon>0$
	sufficiently small. Since $g_\varepsilon$ has degree
	at most two,
	\[
	T_vg_\varepsilon=T_{1+z-z^2}g_\varepsilon.
	\]
	The strict norm inequality established in that proof
	therefore gives
	\[
	\op{T_v}
	\ge\frac{\norm{T_vg_\varepsilon}_{A^q}}
	{\norm{g_\varepsilon}_{A^q}}
	>1=\op{T_u}.
	\]
	
	Moreover, since all the Taylor coefficients of $v$
	belong to $\{-1,1\}$, the coefficientwise definition
	gives $T_v^2=I$. Thus $T_v$ is a bounded involution
	on every $A^q$ with $1\le q<\infty$.
	It is an isometry on $A^2$ by \eqref{eq:A2},
	but not on $A^q$ for any $q\ne2$.
\end{unnumberedremark}

\begin{example}
	For $q=4$, an explicit lower bound for the operator
	norm in Theorem~\ref{thm:nonhilbert} can be obtained
	without using the perturbation argument.
	Let $f(z)=g(z)=1+z-z^2$.
	Then $T_fg=1+z+z^2$, and
	\[
	\begin{aligned}
		g^2&=1+2z-z^2-2z^3+z^4,\\
		(T_fg)^2&=1+2z+3z^2+2z^3+z^4.
	\end{aligned}
	\]
	Applying \eqref{eq:A2} to these squares gives
	\[
	\begin{aligned}
		\norm{g}_{A^4}^4
		=\norm{g^2}_{A^2}^2=1+\frac42+\frac13+\frac44+\frac15
		=\frac{68}{15},\\
		\norm{T_fg}_{A^4}^4
		=\norm{(T_fg)^2}_{A^2}^2=1+\frac42+\frac93+\frac44+\frac15
		=\frac{36}{5}.
	\end{aligned}
	\]
	Consequently,
	\[
	\op[4]{T_f}
	\ge
	\frac{\norm{T_fg}_{A^4}}{\norm{g}_{A^4}}
	=\left(\frac{36/5}{68/15}\right)^{1/4}
	=\left(\frac{27}{17}\right)^{1/4}>1.
	\]
\end{example}


The perturbation formula \eqref{eq:quadratic-perturbation}
also provides a direct proof of the noncontractivity
of Taylor partial sum projections for $q\ne2$.

\begin{theorem}\label{thm:partial-sums}
	Let $1\le q<\infty$ and let $N\ge1$ be an integer.
	Set $s_N(z)=\sum_{n=0}^N z^n$ and define the Taylor
	partial sum operator $S_N=T_{s_N}$ by
	\[
	(S_Ng)(z)=\sum_{n=0}^N b_nz^n,\qquad
	g(z)=\sum_{n=0}^{\infty}b_nz^n.
	\]
	Then $S_N$ is a bounded projection on $A^q$ of
	rank $N+1$, and
	\[
	\op{S_N}
	\begin{cases}
		=1,&q=2,\\
		>1,&q\ne2.
	\end{cases}
	\]
	In particular, for every $q\ne2$, the degree-one
	polynomial symbol $f(z)=1+z$ satisfies
	\[
	\op{T_f}>1=\sup_{n\ge0}|a_n|,
	\]
	where $a_n$ are its Taylor coefficients.
	Thus degree one is the smallest possible degree
	of a polynomial counterexample to the exact norm
	formula in Theorem~\ref{thm:hilbert}.
\end{theorem}

\begin{proof}
	Since $s_N$ is a polynomial, $D^1s_N\in A^1$,
	and \eqref{eq:upper} gives the boundedness of $S_N$.
	Its coefficients equal one for $0\le n\le N$
	and zero otherwise. Thus
	\[
	S_N^2=S_N,\qquad
	\operatorname{Ran}(S_N)
	=\operatorname{span}\{1,z,\ldots,z^N\}.
	\]
	Consequently, $S_N$ is a bounded projection of
	rank $N+1$. By Theorem~\ref{thm:hilbert},
	we have $\op[2]{S_N}=1$.
	
	Fix $q\ne2$ and set $s=q/2$ and $c=-(s-1)/2$.
	For sufficiently small $\varepsilon>0$, take
	\[
	g_\varepsilon(z)=G_{\varepsilon,c,N}(z)
	=1+\varepsilon z^N+c\varepsilon^2z^{2N}.
	\]
	Since $2N>N$, we have
	\[
	S_Ng_\varepsilon(z)
	=G_{\varepsilon,0,N}(z)
	=1+\varepsilon z^N.
	\]
	The choice of $c$ makes the fourth-order coefficient
	in \eqref{eq:quadratic-perturbation} vanish for the
	input polynomial. Applying that expansion with
	$d=0$ and $d=c$, respectively, and subtracting,
	we obtain
	\[
	\begin{aligned}
		\norm{S_Ng_\varepsilon}_{A^q}^q
		-\norm{g_\varepsilon}_{A^q}^q
		&=\frac{s^2}{2N+1}
		\left[
		\left(\frac{s-1}{2}\right)^2
		-\left(c+\frac{s-1}{2}\right)^2
		\right]\varepsilon^4+O(\varepsilon^6)\\
		&=\frac{s^2(s-1)^2}{4(2N+1)}
		\varepsilon^4+O(\varepsilon^6).
	\end{aligned}
	\]
	Since $s\ne1$, the leading coefficient is strictly
	positive. Hence, for fixed $q$ and $N$ and all
	sufficiently small $\varepsilon>0$,
	\[
	\norm{S_Ng_\varepsilon}_{A^q}^q
	>\norm{g_\varepsilon}_{A^q}^q.
	\]
	Since $g_\varepsilon(0)=1$, we conclude that
	\[
	\op{S_N}\ge
	\frac{\norm{S_Ng_\varepsilon}_{A^q}}
	{\norm{g_\varepsilon}_{A^q}}>1.
	\]
	
	Taking $N=1$ gives the asserted degree-one
	counterexample. On the other hand, for any constant
	symbol $f\equiv a_0$, we have $T_f=a_0R_0$,
	so Lemma~\ref{lem:contraction} gives
	\[
	\op{T_f}=|a_0|=\sup_{n\ge0}|a_n|.
	\]
	Therefore, degree one is minimal.
\end{proof}

The noncontractivity of $S_N$ for $q\ne2$ also follows
from a more general result on idempotent coefficient
multipliers on generalized Bergman spaces in the
first version of the preprint by Fu, Guo and Li
\cite[Proposition~2.7]{FGL2025}.
Our argument, based on the same perturbation expansion
as in Theorem~\ref{thm:nonhilbert}, provides an explicit
polynomial test function.

Combining Theorems~\ref{thm:hilbert}
and~\ref{thm:partial-sums}, we conclude that
$q=2$ is the unique exponent in $[1,\infty)$
for which the identity
\[
\op{T_f}=\sup_{n\ge0}|a_n|
\]
holds for every polynomial symbol
$f(z)=\sum_{n\ge0}a_nz^n$.
In contrast to Taylor partial sum projections,
the Fej\'er operators $T_{p_m}$ have norm one
for every $1\le q<\infty$, by
Theorem~\ref{thm:fejer}.

We now turn from fixed-exponent norm estimates to
the study of multiplier norms across the Bergman
scale, using the Cauchy-transform space $\mathcal K$
introduced in Section~1.

 By classical disk-algebra duality
\cite[Theorem~4.2.2]{CMR2006}, for every $f\in H(\D)$,
\begin{equation}\label{eq:cauchy-dual}
	\norm{f}_{\mathcal K}
	=
	\sup_{\substack{P\in\C[z]\\\norm{P}_\infty\le1}}
	|(T_fP)(1)|,
\end{equation}
where infinite values are allowed.
Indeed, under our kernel convention, every representing
measure $\mu\in\mathcal M(f)$ satisfies
\[
(T_fP)(1)=\int_{\mathbb T}P(\xi)\dd\mu(\xi),
\qquad P\in\C[z].
\]
Consequently,
\[
|(T_fP)(1)|
\le \norm{P}_\infty|\mu|(\mathbb T).
\]
Taking the infimum over all representing measures gives
the inequality ``$\ge$'' in \eqref{eq:cauchy-dual}.
Conversely, if the functional $P\mapsto(T_fP)(1)$
is bounded with respect to the supremum norm,
it extends continuously to the disk algebra.
The Hahn--Banach theorem and the Riesz representation
theorem yield a representing measure for $f$
whose total variation equals the norm of this functional.
This proves the reverse inequality and shows that
the supremum in \eqref{eq:cauchy-dual} is finite
precisely when $f\in\mathcal K$.

Moreover, for each $f\in\mathcal K$, there exists a
unique representing measure $\mu_f\in\mathcal M(f)$
such that
\[
\norm{f}_{\mathcal K}=|\mu_f|(\mathbb T);
\]
see \cite[Proposition~4.1.4]{CMR2006}.

\begin{theorem}\label{thm:uniform-exponents}
	Let $f\in H(\D)$. Then, in the extended nonnegative
	real numbers,
	\begin{equation}\label{eq:uniform-exponents}
		\sup_{1\le q<\infty}N_q(f)
		=\lim_{q\to\infty}N_q(f)
		=N_\infty(f)
		=\norm{f}_{\mathcal K}.
	\end{equation}
	In particular, the following conditions are equivalent:
	\begin{enumerate}
		\item[\textup{(i)}]
		$\displaystyle\sup_{1\le q<\infty}N_q(f)<\infty$;
		\item[\textup{(ii)}]
		$\displaystyle\liminf_{q\to\infty}N_q(f)<\infty$;
		\item[\textup{(iii)}]
		$T_f\in\mathcal L(H^\infty)$;
		\item[\textup{(iv)}]
		$f\in\mathcal K$.
	\end{enumerate}
\end{theorem}

\begin{proof}
	Suppose first that $f\in\mathcal K$ and choose
	$\mu\in\mathcal M(f)$.
	Expanding the kernel in \eqref{eq:cauchy-measure}
	gives
	\[
	a_n=\int_{\mathbb T}\xi^n\dd\mu(\xi),
	\qquad n\ge0.
	\]
	For $g\in H(\D)$ and each fixed $z\in\D$,
	the Taylor series of $g(\xi z)$ converges uniformly
	in $\xi\in\mathbb T$.
	Termwise integration therefore gives
	\[
	(T_fg)(z)=\int_{\mathbb T}g(\xi z)\dd\mu(\xi).
	\]
	Since rotations are isometries on $A^q$,
	Minkowski's integral inequality yields, for
	$1\le q<\infty$ and $g\in A^q$,
	\[
	\begin{aligned}
		\norm{T_fg}_{A^q}
		\le\int_{\mathbb T}
		\norm{R_\xi g}_{A^q}\dd|\mu|(\xi)=|\mu|(\mathbb T)\norm{g}_{A^q}.
	\end{aligned}
	\]
	Similarly, for $g\in H^\infty$,
	\[
	\norm{T_fg}_\infty
	\le|\mu|(\mathbb T)\norm{g}_\infty.
	\]
	Taking the infimum over $\mu\in\mathcal M(f)$ gives
	\[
	\sup_{1\le q<\infty}N_q(f)
	\le\norm{f}_{\mathcal K},
	\qquad
	N_\infty(f)\le\norm{f}_{\mathcal K}.
	\]
	Both inequalities hold trivially if $f\notin\mathcal K$.
	
	For the reverse estimates, let $P\in\C[z]$
	satisfy $\norm{P}_\infty\le1$.
	Since $T_fP$ is a polynomial, we have
	\[
	N_\infty(f)
	\ge\norm{T_fP}_\infty
	\ge|(T_fP)(1)|.
	\]
	Taking the supremum over all such polynomials
	and using \eqref{eq:cauchy-dual}, we obtain
	\[
	N_\infty(f)\ge\norm{f}_{\mathcal K}.
	\]
	Consequently,
	\[
	N_\infty(f)=\norm{f}_{\mathcal K}.
	\]
	
	Moreover, since the area measure is normalized,
	$\norm{P}_{A^q}\le\norm{P}_\infty\le1$.
	Hence, for every $1\le q<\infty$,
	\[
	N_q(f)\ge\norm{T_fP}_{A^q}.
	\]
	By the standard limit of $L^q$ norms,
	\[
	\lim_{q\to\infty}\norm{T_fP}_{A^q}
	=\norm{T_fP}_\infty.
	\]
	It follows that
	\[
	\liminf_{q\to\infty}N_q(f)
	\ge\norm{T_fP}_\infty
	\ge|(T_fP)(1)|.
	\]
	Taking the supremum over all polynomials $P$
	with $\norm{P}_\infty\le1$ and applying
	\eqref{eq:cauchy-dual} again yields
	\[
	\liminf_{q\to\infty}N_q(f)
	\ge\norm{f}_{\mathcal K}.
	\]
	
	Combining this lower estimate with the preceding
	uniform upper estimate, we obtain
	\[
	\begin{aligned}
		\norm{f}_{\mathcal K}
		\le\liminf_{q\to\infty}N_q(f)\le\limsup_{q\to\infty}N_q(f)\le\sup_{1\le q<\infty}N_q(f)\le\norm{f}_{\mathcal K}.
	\end{aligned}
	\]
	All inequalities are valid in the extended
	nonnegative real numbers.
	Together with $N_\infty(f)=\norm{f}_{\mathcal K}$,
	this proves \eqref{eq:uniform-exponents}.
	The stated equivalences follow immediately.
\end{proof}

The identity \eqref{eq:uniform-exponents} concerns the entire scale of exponents rather than an explicit norm formula at any particular finite exponent. We next apply it to normalized contractive multipliers.

As an application of \eqref{eq:uniform-exponents},
we characterize normalized Hadamard multipliers
that are contractive across the Bergman scale.

\begin{corollary}\label{cor:measure}
	Let $f\in H(\D)$ with $f(0)=1$.
	The following conditions are equivalent:
	\begin{enumerate}
		\item[\textup{(i)}]
		$N_q(f)=1$ for every $1\le q<\infty$;
		\item[\textup{(ii)}]
		$\displaystyle\liminf_{q\to\infty}N_q(f)=1$;
		\item[\textup{(iii)}]
		$N_\infty(f)=1$;
		\item[\textup{(iv)}]
		$f$ has a representation \eqref{eq:cauchy-measure}
		with a Borel probability measure on $\mathbb T$;
		\item[\textup{(v)}]
		$\operatorname{Re}f(z)>1/2$ for every $z\in\D$.
	\end{enumerate}
\end{corollary}

\begin{proof}
	Since $f(0)=1$, we have $T_f1=1$ and hence
	$N_q(f)\ge1$ for every $1\le q\le\infty$.
	The equivalence of \textup{(i)}, \textup{(ii)}
	and \textup{(iii)} therefore follows from
	Theorem~\ref{thm:uniform-exponents}.
	
	By \eqref{eq:uniform-exponents}, condition
	\textup{(iii)} is equivalent to
	$\norm{f}_{\mathcal K}=1$.
	The minimum-norm representation gives a measure
	$\mu\in\mathcal M(f)$ satisfying
	\[
	|\mu|(\mathbb T)=1=\mu(\mathbb T),
	\]
	where the last equality follows from $f(0)=1$.
	Writing $\dd\mu=\omega\dd|\mu|$ with
	$|\omega|=1$ almost everywhere with respect
	to $|\mu|$, we have
	\[
	\begin{aligned}
		\int_{\mathbb T}(1-\operatorname{Re}\omega)
		\dd|\mu|
		&=|\mu|(\mathbb T)
		-\operatorname{Re}\mu(\mathbb T)\\
		&=0.
	\end{aligned}
	\]
	Since $1-\operatorname{Re}\omega\ge0$,
	it follows that $\omega=1$ almost everywhere
	with respect to $|\mu|$.
	Thus $\mu=|\mu|$ is a probability measure.
	Conversely, a probability representing measure gives
	\[
	1=|f(0)|\le\norm{f}_{\mathcal K}\le1.
	\]
	This proves the equivalence of \textup{(iii)}
	and \textup{(iv)}.
	
	Finally, the equivalence of \textup{(iv)} and
	\textup{(v)} follows from the classical Herglotz
	representation theorem
	\cite[Theorem~1.8.9]{CMR2006}
	applied to $2f-1$, since $(2f-1)(0)=1$.
	Under our kernel convention, the corresponding
	representation is
	\[
	2f(z)-1
	=\int_{\mathbb T}\frac{1+\xi z}{1-\xi z}\dd\mu(\xi),
	\]
	where $\mu$ is a probability measure on $\mathbb T$.
\end{proof}

\begin{remark}
	A Borel probability measure $\nu$ on $\overline{\D}$
	also gives a normalized symbol satisfying
	Corollary~\ref{cor:measure} via
	\[
	f(z)=\int_{\overline{\D}}
	\frac{1}{1-\xi z}\dd\nu(\xi).
	\]
	Indeed, the integral defines a holomorphic function
	with $f(0)=1$, and
	\[
	\operatorname{Re}\frac{1}{1-\xi z}-\frac12
	=\frac{1-|\xi z|^2}{2|1-\xi z|^2}>0
	\]
	for $\xi\in\overline{\D}$ and $z\in\D$.
	Hence $\operatorname{Re}f(z)>1/2$ on $\D$.
	
	If $\nu$ is supported on $\{|\xi|\le r\}$
	for some $0\le r<1$, differentiation under the
	integral gives
	\[
	D^1f(z)=\int_{\overline{\D}}
	\frac{1}{(1-\xi z)^2}\dd\nu(\xi).
	\]
	Consequently,
	\[
	|D^1f(z)|
	\le\int_{\overline{\D}}
	\frac{\dd\nu(\xi)}{|1-\xi z|^2}
	\le\frac{1}{(1-r)^2},
	\]
	so that $D^1f\in H^\infty\subset A^1$.
	
	This probability-measure formulation includes the
	dilation symbols $f_t(z)=(1-tz)^{-1}$ via
	$\nu=\delta_t$, and the Fej\'er symbols $p_m$
	via
	\[
	\dd\nu(e^{i\theta})
	=K_m(\theta)\frac{\dd\theta}{2\pi},
	\]
	by \eqref{eq:fejer-moments}.
	It also includes the identity symbol
	$f(z)=(1-z)^{-1}$ via $\nu=\delta_1$,
	for which $T_f=I$ but $D^1f\notin A^1$
	(see \eqref{eq:divergent}).
	Thus the probability-measure representation does
	not imply the integrability condition
	$D^1f\in A^1$ in \eqref{eq:upper}.
\end{remark}
\section{Strong convergence and finite-rank approximation}

Fix $1\le q<\infty$. A sequence $(S_m)$ in
$\mathcal L(A^q)$ is said to converge to
$S\in\mathcal L(A^q)$ in the strong operator topology
(SOT), written $S_m\xrightarrow{\SOT}S$, if
\[
\norm{S_mg-Sg}_{A^q}\longrightarrow0
\qquad\text{for every }g\in A^q.
\]

Karapetyants and Samko \cite[Section~3.6]{KS2020}
studied strong approximation of the identity,
including approximation by Taylor partial sums
on $A^q$ for $1<q<\infty$.
Under the correspondence \eqref{eq:HB-correspondence},
the Taylor coefficients $c_{m,n}$ of the kernels
$h_m$ and those $a_{m,n}$ of the corresponding
symbols $f_m=D^{-1}h_m$ satisfy
$a_{m,n}=c_{m,n}/(n+1)$.
Thus their coefficient condition $c_{m,n}\to n+1$
is equivalent to $a_{m,n}\to1$ for every $n\ge0$.
The following theorem characterizes strong operator
convergence to an arbitrary bounded Hadamard multiplier
for the full range $1\le q<\infty$.

\begin{theorem}\label{thm:sot}
	Let $1\le q<\infty$ and let
	$f_m(z)=\sum_{n=0}^{\infty}a_{m,n}z^n\in H(\D)$
	for $m\ge1$. Suppose that
	$T_{f_m}\in\mathcal L(A^q)$ for every $m$.
	Then $(T_{f_m})$ converges in the strong operator
	topology on $A^q$ if and only if
	\begin{equation}\label{eq:sot}
		M_{\mathrm{op}}:=\sup_m\op{T_{f_m}}<\infty,
		\qquad
		\lim_{m\to\infty}a_{m,n}=a_n\in\C
		\quad\text{for every }n\ge0.
	\end{equation}
	In this case,
	$f(z)=\sum_{n=0}^{\infty}a_nz^n$ belongs to $H(\D)$,
	$T_f\in\mathcal L(A^q)$, and
	$T_{f_m}\xrightarrow{\SOT}T_f$. Moreover,
	\begin{equation}\label{eq:sot-lsc}
		\op{T_f}\le\liminf_{m\to\infty}\op{T_{f_m}}.
	\end{equation}
\end{theorem}

\begin{proof}
	Suppose first that $T_{f_m}\xrightarrow{\SOT}S$
	for some $S\in\mathcal L(A^q)$.
	Since $A^q$ is a Banach space, the uniform
	boundedness principle gives $M_{\mathrm{op}}<\infty$.
	For each $n\ge0$,
	\[
	T_{f_m}(z^n)=a_{m,n}z^n
	\longrightarrow S(z^n)
	\quad\text{in }A^q.
	\]
	Since $\operatorname{span}\{z^n\}$ is closed in $A^q$,
	there exists $a_n\in\C$ such that
	$S(z^n)=a_nz^n$ and $a_{m,n}\to a_n$.
	This proves necessity.
	
	Conversely, assume \eqref{eq:sot}.
	Proposition~\ref{prop:coefficient} gives
	$|a_{m,n}|\le M_{\mathrm{op}}$, and hence
	$|a_n|\le M_{\mathrm{op}}$ for every $n\ge0$.
	Consequently,
	$f(z)=\sum_{n=0}^{\infty}a_nz^n$
	defines a holomorphic function on $\D$.
	
	Let $g(z)=\sum_{n=0}^{\infty}b_nz^n\in A^q$.
	For each $0<r<1$,
	\[
	\sup_{|z|\le r}
	|(T_{f_m}g)(z)-(T_fg)(z)|
	\le
	\sum_{n=0}^{\infty}
	|a_{m,n}-a_n|\,|b_n|r^n.
	\]
For each fixed $n\ge0$, the corresponding summand
tends to zero as $m\to\infty$ and is bounded by
$2M_{\mathrm{op}}|b_n|r^n$, independently of $m$.
Since $\sum_{n=0}^{\infty}|b_n|r^n<\infty$,
dominated convergence for series yields
\[
T_{f_m}g\longrightarrow T_fg
\quad\text{locally uniformly in }\D
\quad\text{as }m\to\infty.
\]
	Fatou's lemma therefore yields
	\[
	\begin{aligned}
		\norm{T_fg}_{A^q}^q
		=\int_{\D}|(T_fg)(z)|^q\dd\sigma(z)
		\le\liminf_{m\to\infty}
		\norm{T_{f_m}g}_{A^q}^q
		\le
		\left(\liminf_{m\to\infty}\op{T_{f_m}}\right)^q
		\norm{g}_{A^q}^q.
	\end{aligned}
	\]
	Thus $T_f\in\mathcal L(A^q)$ and
	\[
	\op{T_f}
	\le\liminf_{m\to\infty}\op{T_{f_m}}
	\le M_{\mathrm{op}},
	\]
	which proves \eqref{eq:sot-lsc}.
	
We now establish strong operator convergence
by polynomial density.
For any fixed polynomial $h(z)=\sum_{n=0}^N d_nz^n$,
coefficientwise convergence gives
\[
\norm{T_{f_m}h-T_fh}_{A^q}
\le\sum_{n=0}^N
|d_n|\,|a_{m,n}-a_n|\norm{z^n}_{A^q}
\longrightarrow0
\qquad(m\to\infty).
\]
	For arbitrary $g\in A^q$ and any polynomial $h$,
	we have
	\[
	\begin{aligned}
		\norm{T_{f_m}g-T_fg}_{A^q}
		&\le\norm{T_{f_m}(g-h)}_{A^q}+\norm{T_{f_m}h-T_fh}_{A^q}+\norm{T_f(h-g)}_{A^q}\\
		&\le 2M_{\mathrm{op}}\norm{g-h}_{A^q}
		+\norm{T_{f_m}h-T_fh}_{A^q}.
	\end{aligned}
	\]
	Taking the upper limit as $m\to\infty$ gives
	\[
	\limsup_{m\to\infty}
	\norm{T_{f_m}g-T_fg}_{A^q}
	\le2M_{\mathrm{op}}\norm{g-h}_{A^q}.
	\]
	By density of polynomials in $A^q$,
	the right-hand side can be made arbitrarily small.
	Hence $T_{f_m}\xrightarrow{\SOT}T_f$.
	Uniqueness of the strong limit also identifies
	the operator $S$ in the necessity part with $T_f$.
\end{proof}

Taking the identity operator as the limit in
Theorem~\ref{thm:sot}, we obtain the following
strong approximation criterion.

\begin{corollary}\label{cor:identity}
	Let $1\le q<\infty$ and let
	$f_m(z)=\sum_{n=0}^{\infty}a_{m,n}z^n\in H(\D)$
	for $m\ge1$, with $T_{f_m}\in\mathcal L(A^q)$
	for every $m$. Then $T_{f_m}\xrightarrow{\SOT}I$
	if and only if
	\[
	\sup_{m\ge1}\op{T_{f_m}}<\infty,\qquad
	\lim_{m\to\infty}a_{m,n}=1
	\quad\text{for every }n\ge0.
	\]
\end{corollary}

\begin{proof}
	The identity operator corresponds to the symbol
	$f(z)=(1-z)^{-1}$, whose Taylor coefficients
	are all equal to one. The assertion follows
	directly from Theorem~\ref{thm:sot}.
\end{proof}
We next establish the lower semicontinuity of the
extended derivative norm $\norm{D^1f}_{A^1}$
under coefficientwise convergence, using the
convention introduced in Section~1.

\begin{theorem}\label{thm:derivative-lsc}
	Let $f_m(z)=\sum_{n=0}^{\infty}a_{m,n}z^n$ and
	$f(z)=\sum_{n=0}^{\infty}a_nz^n$ belong to $H(\D)$, and suppose that
	$a_{m,n}\to a_n$ as $m\to\infty$ for every $n\ge0$. Then, with the
	$A^1$-norms interpreted as extended values in $[0,+\infty]$,
	\begin{equation}\label{eq:derivative-lsc}
		\norm{D^1f}_{A^1}
		\le
		\liminf_{m\to\infty}\norm{D^1f_m}_{A^1}.
	\end{equation}
	No boundedness of the associated Hadamard convolution operators $T_{f_m}$ is
	assumed.
\end{theorem}
\begin{proof}
	Let $\ell_D=\liminf_{m\to\infty}\norm{D^1f_m}_{A^1}$. If $\ell_D=+\infty$,
	there is nothing to prove. Assume therefore that $\ell_D<\infty$, and choose a
	subsequence $\{f_{m_j}\}$ such that
	$\norm{D^1f_{m_j}}_{A^1}\to \ell_D$; in particular,
	$\norm{D^1f_{m_j}}_{A^1}\le M_D$ for some finite $M_D$ and all $j$.
	Applying the coefficient identity \eqref{eq:coefficient-integral} to each
	$f_{m_j}$ gives
	\[
	|a_{m_j,n}|
	=\left|\int_{\D}D^1f_{m_j}(w)\overline w^{\,n}\dd\sigma(w)\right|
	\le M_D,
	\qquad j\ge1,\ n\ge0.
	\]
	Letting $j\to\infty$ yields $|a_n|\le M_D$ for every $n\ge0$.
	
	For each $0<r<1$, we have
	\[
	\sup_{|z|\le r}|D^1f_{m_j}(z)-D^1f(z)|
	\le\sum_{n=0}^\infty (n+1)|a_{m_j,n}-a_n|r^n.
	\]
	Each summand tends to zero as $j\to\infty$, and
	\[
	(n+1)|a_{m_j,n}-a_n|r^n
	\le 2M_D(n+1)r^n,
	\]
	where
	\[
	\sum_{n=0}^\infty 2M_D(n+1)r^n
	=\frac{2M_D}{(1-r)^2}<\infty.
	\]
	By dominated convergence for series, the right-hand side tends to zero as
	$j\to\infty$, so $D^1f_{m_j}\to D^1f$ uniformly on $|z|\le r$. Since
	$0<r<1$ was arbitrary, $D^1f_{m_j}\to D^1f$ pointwise on $\D$. Fatou's lemma
	then gives
	\[
	\int_{\D}|D^1f(z)|\dd\sigma(z)
	\le\liminf_{j\to\infty}\int_{\D}|D^1f_{m_j}(z)|\dd\sigma(z)=\ell_D,
	\]
	which proves \eqref{eq:derivative-lsc}.
\end{proof}

\begin{corollary}\label{cor:divergence}
	Let $f_m(z)=\sum_{n=0}^{\infty}a_{m,n}z^n\in H(\D)$ for $m\ge1$, and suppose
	that $a_{m,n}\to1$ for every $n\ge0$. Then
	\begin{equation}\label{eq:divergence}
		\lim_{m\to\infty}\norm{D^1f_m}_{A^1}=+\infty.
	\end{equation}
	In particular, this conclusion holds if $T_{f_m}\in\mathcal L(A^q)$ for some
	$1\le q<\infty$ and $T_{f_m}$ converges strongly to $I$ on $A^q$.
\end{corollary}
\begin{proof}
	For the identity symbol $f(z)=(1-z)^{-1}$, whose Taylor coefficients are all
	equal to $1$, we have $D^1f(z)=(1-z)^{-2}$; hence
	$\norm{D^1f}_{A^1}=+\infty$ by \eqref{eq:divergent}. Applying
	Theorem~\ref{thm:derivative-lsc} to the coefficientwise limit
	$a_{m,n}\to a_n=1$ yields
	\[
	+\infty=\norm{D^1f}_{A^1}
	\le
	\liminf_{m\to\infty}\norm{D^1f_m}_{A^1},
	\]
	so the lower limit is $+\infty$ and therefore
	$\norm{D^1f_m}_{A^1}\to+\infty$. This proves \eqref{eq:divergence}.
	The last assertion follows from Corollary~\ref{cor:identity}, by which strong
	convergence $T_{f_m}\to I$ implies coefficientwise convergence
	$a_{m,n}\to1$.
\end{proof}

\begin{corollary}\label{cor:examples}
Let $0<t_m<1$ with $t_m\to1$, let $f_{t_m}(z)=(1-t_mz)^{-1}$ as in Theorem~\ref{thm:reverse}, and let $p_m$ be defined by \eqref{eq:fejer}. For every $1\le q<\infty$,
\[
T_{f_{t_m}}\xrightarrow{\SOT} I,\qquad T_{p_m}\xrightarrow{\SOT} I,
\]
whereas $\norm{D^1f_{t_m}}_{A^1}\to\infty$ and $\norm{D^1p_m}_{A^1}\to\infty$.
\end{corollary}
\begin{proof}
	By Theorems~\ref{thm:reverse} and~\ref{thm:fejer}, both operator
	sequences have norm one. For each fixed $n\ge0$, we have
	$t_m^n\to1$; moreover, $1-n/(m+1)\to1$ as $m\to\infty$, the
	latter holding for $m\ge n$. Corollary~\ref{cor:identity} gives the
	two strong convergence assertions, and Corollary~\ref{cor:divergence}
	gives the two divergence assertions.
\end{proof}

\begin{remark}
Corollary~\ref{cor:divergence} shows that conditions (i) and (ii) of \cite[Theorem~5.1]{KM2020}, reproduced in \eqref{eq:KMhyp}, cannot hold simultaneously. Consequently, the implication in that theorem is vacuously true: its sufficient conditions are never satisfied. The converse envisaged in \cite[Section~6]{KM2020}, if asserted without the proposed reverse estimate, is false: Corollary~\ref{cor:examples} gives strong convergence to $I$ with divergent derivative norms. Corollary~\ref{cor:identity} supplies a necessary and sufficient condition by replacing the uniform derivative norm bound with uniform boundedness of the operator norms.
\end{remark}

The preceding Fej\'er approximation of the identity yields a characterization of boundedness and an approximation formula for the operator norm of arbitrary bounded Hadamard convolution operators.

\begin{theorem}\label{thm:finite-rank-norm}
Let $1\le q<\infty$, let $f\in H(\D)$, and let $p_m$ be given by \eqref{eq:fejer}. For $m\ge0$, set $f_m=f*p_m$. Each $f_m$ is a polynomial of degree at most $m$ (or is identically zero), and $T_{f_m}$ is a bounded finite-rank operator on $A^q$. The following conditions are equivalent:
\begin{enumerate}
\item[\textup{(i)}] $T_f\in\mathcal L(A^q)$;
\item[\textup{(ii)}] $\displaystyle\sup_{m\ge0}\op{T_{f_m}}<\infty$.
\end{enumerate}
If either condition holds, then
\begin{equation}\label{eq:finite-rank-norm}
T_{f_m}\xrightarrow{\SOT}T_f,
\qquad \op{T_f}=\sup_{m\ge0}\op{T_{f_m}}=\lim_{m\to\infty}\op{T_{f_m}}.
\end{equation}
\end{theorem}
\begin{proof}
	Write $f(z)=\sum_{n=0}^\infty a_nz^n$. Then
	\[
	f_m(z)=\sum_{n=0}^m\left(1-\frac{n}{m+1}\right)a_nz^n,
	\]
	so the Taylor coefficients of $f_m$ are
	\[
	a_{m,n}=\begin{cases}
		\left(1-\dfrac{n}{m+1}\right)a_n,&0\le n\le m,\\[3pt]
		0,&n>m.
	\end{cases}
	\]
	Since $f_m$ is a polynomial, $D^1f_m\in A^1$, and \eqref{eq:upper}
	shows that $T_{f_m}$ is bounded. Its range is contained in the
	polynomials of degree at most $m$, so $T_{f_m}$ has finite rank. By
	associativity and commutativity of the Hadamard product of symbols,
	\[
	T_{f_m}=T_{p_m}T_f=T_fT_{p_m}
	\quad\text{on }H(\D).
	\]
	
	Suppose first that (i) holds. By Theorem~\ref{thm:fejer} and
	submultiplicativity of the operator norm,
	\[
	\op{T_{f_m}}\le\op{T_{p_m}}\op{T_f}=\op{T_f}.
	\]
	Taking the supremum over $m\ge0$ proves (ii). For each $g\in A^q$,
	Corollary~\ref{cor:examples} gives
	\[
	\norm{T_{f_m}g-T_fg}_{A^q}
	=\norm{T_{p_m}(T_fg)-T_fg}_{A^q}\longrightarrow0.
	\]
	Applying the lower semicontinuity inequality \eqref{eq:sot-lsc} of
	Theorem~\ref{thm:sot} to the convergent sequence $T_{f_m}g$ yields
	\[
	\op{T_f}\le\liminf_{m\to\infty}\op{T_{f_m}}
	\le\limsup_{m\to\infty}\op{T_{f_m}}\le\op{T_f}.
	\]
	Hence
	\[
	\op{T_f}=\lim_{m\to\infty}\op{T_{f_m}}
	=\sup_{m\ge0}\op{T_{f_m}},
	\]
	which proves \eqref{eq:finite-rank-norm} under condition (i).
	
	Conversely, suppose (ii) holds. For each fixed $n\ge0$, the displayed
	formula for $a_{m,n}$ gives $a_{m,n}\to a_n$ as $m\to\infty$. Since the
	operators $T_{f_m}$ are bounded and their norms are uniformly bounded by
	(ii), Theorem~\ref{thm:sot} (applied with $m\ge1$) shows that
	$T_f\in\mathcal L(A^q)$ and $T_{f_m}\xrightarrow{\SOT}T_f$. Thus (i)
	holds. Finally, the preceding uniform bound $\op{T_{f_m}}\le\op{T_f}$
	and the lower semicontinuity \eqref{eq:sot-lsc} together imply
	\[
	\limsup_{m\to\infty}\op{T_{f_m}}\le\op{T_f}
	\le\liminf_{m\to\infty}\op{T_{f_m}},
	\]
	so the norm identities in \eqref{eq:finite-rank-norm} follow.
\end{proof}
\noindent The norm identities in \eqref{eq:finite-rank-norm} provide
finite-rank approximations to the operator norm, but they do not yield
an explicit formula for the norm in terms of the symbol when $q\ne2$.
Moreover, convergence of the numerical values of the operator norms does
not imply convergence in the operator norm topology. For instance, taking
$f(z)=(1-z)^{-1}$ gives $f_m=p_m$; since
$(I-T_{p_m})z^{m+1}=z^{m+1}$, it follows that
$\op{I-T_{p_m}}\ge1$ for every $m$.

The next consequence identifies precisely when the Fej\'er approximation
in Theorem~\ref{thm:finite-rank-norm} converges in the operator norm
topology.

\begin{corollary}\label{cor:compact-fejer}
Let $1\le q<\infty$ and suppose $T_f\in\mathcal L(A^q)$. With $f_m=f*p_m$ as in Theorem~\ref{thm:finite-rank-norm}, the following conditions are equivalent:
\begin{enumerate}
\item[\textup{(i)}] $T_f$ is compact on $A^q$;
\item[\textup{(ii)}] $\displaystyle\lim_{m\to\infty}\op{T_{f_m}-T_f}=0$.
\end{enumerate}
\end{corollary}
\begin{proof}
	If (ii) holds, then $T_f$ is the operator norm limit of a sequence of
	finite-rank operators. Since every finite-rank operator is compact and
	the compact operators form a norm-closed subspace of $\mathcal L(A^q)$,
	$T_f$ is compact.
	
	Conversely, suppose (i) holds. Let
	$B_q=\{g\in A^q:\norm{g}_{A^q}\le1\}$ be the closed unit ball, and set
	$K=\overline{T_f(B_q)}$, the closure being taken in the $A^q$ norm.
	Since $T_f$ is compact, $K$ is compact in $A^q$. By
	Theorem~\ref{thm:fejer} and Corollary~\ref{cor:examples},
	$\op{T_{p_m}}=1$ and $T_{p_m}\xrightarrow{\SOT}I$; in particular,
	\[
	\op{T_{p_m}-I}\le\op{T_{p_m}}+\op I=2.
	\]
	
	Let $\varepsilon>0$, and choose a finite $\varepsilon/4$-net
	$\{h_1,\ldots,h_J\}\subset K$ for $K$. Since the set
	$\{h_1,\ldots,h_J\}$ is finite, strong convergence ensures that, for all
	sufficiently large $m$,
	\[
	\max_{1\le j\le J}\norm{(T_{p_m}-I)h_j}_{A^q}<\varepsilon/2.
	\]
	For each $h\in K$, choose $h_j$ with
	$\norm{h-h_j}_{A^q}<\varepsilon/4$. Then
	\[
	\begin{aligned}
		\norm{(T_{p_m}-I)h}_{A^q}
		&\le\norm{(T_{p_m}-I)(h-h_j)}_{A^q}
		+\norm{(T_{p_m}-I)h_j}_{A^q}\\
		&\le2\norm{h-h_j}_{A^q}
		+\norm{(T_{p_m}-I)h_j}_{A^q}
		<\varepsilon.
	\end{aligned}
	\]
	Hence, for all sufficiently large $m$,
	\[
	\sup_{h\in K}\norm{(T_{p_m}-I)h}_{A^q}\le\varepsilon,
	\]
	so the convergence is uniform on $K$. Finally, since
	$T_{f_m}=T_{p_m}T_f$,
	\[
	\begin{aligned}
		\op{T_{f_m}-T_f}
		&=\sup_{g\in B_q}\norm{(T_{p_m}-I)T_fg}_{A^q}\\
		&\le\sup_{h\in K}\norm{(T_{p_m}-I)h}_{A^q}
		\longrightarrow0.
	\end{aligned}
	\]
	Thus (ii) holds.
\end{proof}

The preceding compactness criterion concerns a fixed exponent. We now consider the stronger approximation problem in which the operator norm error is required to be small uniformly over all $1\le q<\infty$. Theorem~\ref{thm:uniform-exponents} makes this problem tractable through the classical norm structure of $\mathcal K$.

Let $\lambda$ denote normalized arc length measure on $\mathbb T$. For
$f\in\mathcal K$ and any $\mu\in\mathcal M(f)$, write
$\mu=\mu_a+\mu_s$ for its Lebesgue decomposition relative to $\lambda$,
with $\mu_a\ll\lambda$ and $\mu_s\perp\lambda$. By the F. and M. Riesz
theorem (see \cite[Proposition~2.1.5]{CMR2006}), the singular measure
$\mu_s$ is independent of the choice of $\mu$. Let $f_a$ and $f_s$
denote the Cauchy transforms of $\mu_a$ and $\mu_s$, respectively. These
functions are independent of the choice of $\mu$, since $f_s$ is
determined by $\mu_s$ and $f_a=f-f_s$. Let $\mathcal K_a$ denote the
subspace of Cauchy transforms admitting absolutely continuous
representing measures. We shall use the classical norm decomposition
\begin{equation}\label{eq:cauchy-decomposition}
	\norm{f}_{\mathcal K}=\norm{f_a}_{\mathcal K}+\norm{f_s}_{\mathcal K}
	=\norm{f_a}_{\mathcal K}+|\mu_s|(\mathbb T)
\end{equation}
and the fact that analytic polynomials are dense in $\mathcal K_a$; see
\cite[Propositions~4.1.20 and~4.1.21]{CMR2006}. Moreover,
\cite[Remark~4.2.9]{CMR2006} establishes weak-* convergence of the
Ces\`aro means in $\mathcal K$, norm convergence on $\mathcal K_a$, and
failure of norm convergence for nonzero singular Cauchy transforms. The
following result translates this classical structure to the uniform
Bergman multiplier norm and makes the approximation errors explicit.
\begin{theorem}\label{thm:uniform-approximation}
	Suppose that $f\in\mathcal K$ (equivalently, by
	Theorem~\ref{thm:uniform-exponents},
	$\sup_{1\le q<\infty}N_q(f)<\infty$). Let $\mu_s$ be the singular part
	of a representing measure of $f$, which is independent of the choice of
	that measure, and let $f_m=f*p_m$, with $p_m$ as in \eqref{eq:fejer}.
	Then
	\begin{equation}\label{eq:best-uniform-error}
		\inf_{P\in\C[z]}\;\sup_{1\le q<\infty}\op{T_f-T_P}
		=|\mu_s|(\mathbb T),
	\end{equation}
	and
	\begin{equation}\label{eq:fejer-uniform-error}
		\lim_{m\to\infty}\;\sup_{1\le q<\infty}\op{T_f-T_{f_m}}
		=2|\mu_s|(\mathbb T).
	\end{equation}
	In particular, the following conditions are equivalent:
	\begin{enumerate}
		\item[\textup{(i)}] $f$ admits an absolutely continuous representing measure on $\mathbb T$;
		\item[\textup{(ii)}] $\displaystyle\inf_{P\in\C[z]}\sup_{1\le q<\infty}\op{T_f-T_P}=0$;
		\item[\textup{(iii)}] $\displaystyle\lim_{m\to\infty}\sup_{1\le q<\infty}\op{T_f-T_{f_m}}=0$.
	\end{enumerate}
\end{theorem}
\begin{proof}
	By Theorem~\ref{thm:uniform-exponents} and the linearity of the
	multiplier symbol, for each polynomial $P$ we have
	\[
	\sup_{1\le q<\infty}\op{T_f-T_P}=\norm{f-P}_{\mathcal K}.
	\]
	Since every polynomial $P$ belongs to $\mathcal K_a$, the singular part
	of a representing measure of $f-P$ is still $\mu_s$. Thus
	\eqref{eq:cauchy-decomposition} gives
	\[
	\norm{f-P}_{\mathcal K}=\norm{f_a-P}_{\mathcal K}+|\mu_s|(\mathbb T).
	\]
	Taking the infimum over $P\in\C[z]$ and using the density of
	polynomials in $\mathcal K_a$ proves \eqref{eq:best-uniform-error}.
	
	For the Fej\'er error, set $(\mathcal F_m h)(z)=(h*p_m)(z)$ for
	$h\in\mathcal K$. Theorem~\ref{thm:uniform-exponents}, the contraction
	property $N_q(p_m)=1$ from Theorem~\ref{thm:fejer}, and
	$T_{\mathcal F_m h}=T_{p_m}T_h$ give
	\begin{equation}\label{eq:fejer-cauchy-contraction}
		\norm{\mathcal F_m h}_{\mathcal K}
		=\sup_{1\le q<\infty}N_q(\mathcal F_m h)
		\le\sup_{1\le q<\infty}N_q(h)=\norm{h}_{\mathcal K}.
	\end{equation}
	For a fixed polynomial $P=\sum_{n=0}^d c_nz^n$, the coefficients of
	$\mathcal F_m P$ tend to those of $P$, and $\norm{z^n}_{\mathcal K}=1$
	by \eqref{eq:cauchy-dual}. Hence
	$\norm{\mathcal F_m P-P}_{\mathcal K}\to0$. For any $P\in\C[z]$,
	\eqref{eq:fejer-cauchy-contraction} now gives
	\[
	\norm{\mathcal F_m f_a-f_a}_{\mathcal K}
	\le 2\norm{f_a-P}_{\mathcal K}+\norm{\mathcal F_m P-P}_{\mathcal K}.
	\]
	By polynomial density in $\mathcal K_a$, we conclude that
	\begin{equation}\label{eq:fejer-ac-convergence}
		\norm{\mathcal F_m f_a-f_a}_{\mathcal K}\longrightarrow0.
	\end{equation}
	
	For the singular component, the coefficients of $\mathcal F_m f_s$
	converge to those of $f_s$. Consequently, for any polynomial $P$ with
	$\norm{P}_\infty\le1$,
	\[
	|(T_{f_s}P)(1)|=\lim_{m\to\infty}|(T_{\mathcal F_m f_s}P)(1)|
	\le\liminf_{m\to\infty}\norm{\mathcal F_m f_s}_{\mathcal K}.
	\]
	Taking the supremum over $P$ and using \eqref{eq:cauchy-dual} gives
	\[
	\norm{f_s}_{\mathcal K}
	\le\liminf_{m\to\infty}\norm{\mathcal F_m f_s}_{\mathcal K}.
	\]
	On the other hand, applying \eqref{eq:fejer-cauchy-contraction} with
	$h=f_s$ yields
	$\norm{\mathcal F_m f_s}_{\mathcal K}\le\norm{f_s}_{\mathcal K}$, and
	hence
	\[
	\limsup_{m\to\infty}\norm{\mathcal F_m f_s}_{\mathcal K}
	\le\norm{f_s}_{\mathcal K}.
	\]
	Combining the two inequalities, we obtain
	\begin{equation}\label{eq:fejer-singular-norm}
		\lim_{m\to\infty}\norm{\mathcal F_m f_s}_{\mathcal K}
		=\norm{f_s}_{\mathcal K}=|\mu_s|(\mathbb T).
	\end{equation}
	
	Since $f_m=\mathcal F_m f$ is a polynomial, it is absolutely continuous
	as a Cauchy transform, so the singular part of a representing measure
	of $f-f_m$ remains $\mu_s$. Thus
	\eqref{eq:cauchy-decomposition} gives the exact identity
	\[
	\norm{f-f_m}_{\mathcal K}
	=\norm{f_a-\mathcal F_m f_a-\mathcal F_m f_s}_{\mathcal K}
	+|\mu_s|(\mathbb T).
	\]
	By the reverse triangle inequality,
	\[
	\left|\norm{f_a-\mathcal F_m f_a-\mathcal F_m f_s}_{\mathcal K}
	-\norm{\mathcal F_m f_s}_{\mathcal K}\right|
	\le\norm{f_a-\mathcal F_m f_a}_{\mathcal K}.
	\]
	Combining \eqref{eq:fejer-ac-convergence} and
	\eqref{eq:fejer-singular-norm}, we obtain
	\[
	\lim_{m\to\infty}\norm{f-f_m}_{\mathcal K}=2|\mu_s|(\mathbb T).
	\]
	Applying Theorem~\ref{thm:uniform-exponents} once more to translate
	the Cauchy-transform norm back to the uniform multiplier norm proves
	\eqref{eq:fejer-uniform-error}.
	
	Finally, $f$ admits an absolutely continuous representing measure if
	and only if $\mu_s=0$, by the independence of the singular part. The
	equivalences follow from \eqref{eq:best-uniform-error} and
	\eqref{eq:fejer-uniform-error}.
\end{proof}

Theorem~\ref{thm:uniform-approximation} identifies the singular part
of a representing measure as the precise obstruction to approximation by
polynomial-symbol multipliers uniformly across the Bergman scale. When
this part is nonzero, the limiting Fej\'er error is twice the best
uniform polynomial-symbol approximation error. The best error in
\eqref{eq:best-uniform-error} is an infimum over polynomial symbols; it
does not assert that the infimum is attained by any polynomial. These
formulas involve the supremum over all exponents and do not claim that
analogous distance formulas hold at a fixed exponent $q$.

\begin{example}
	For $f(z)=(1-z)^{-1}$, we have $T_f=I$ and $\mu_s=\delta_1$. Formula
	\eqref{eq:best-uniform-error} shows that the best uniform
	polynomial-symbol approximation error equals $1$. In this case the
	uniform Fej\'er error equals $2$ at every stage, not merely in the
	limit. Indeed, $f_m=p_m$, and since $p_m$ is a polynomial, it belongs
	to $\mathcal K_a$; moreover, $\norm{p_m}_{\mathcal K}=1$ by
	Theorems~\ref{thm:fejer} and~\ref{thm:uniform-exponents}. Therefore
	\eqref{eq:cauchy-decomposition} and \eqref{eq:uniform-exponents} give
	\[
	\sup_{1\le q<\infty}\op{I-T_{p_m}}
	=\norm{f-p_m}_{\mathcal K}=1+\norm{p_m}_{\mathcal K}=2,\qquad m\ge0.
	\]
	Nevertheless, for each fixed $q$, the operators $T_{p_m}$ converge
	strongly to $I$ by Corollary~\ref{cor:examples}.
\end{example}

\begin{remark}
	If $D^1f\in A^1$, then \eqref{eq:upper} gives
	$\sup_{1\le q<\infty}N_q(f)\le\norm{D^1f}_{A^1}<\infty$, and
	Theorem~\ref{thm:uniform-exponents} therefore yields $f\in\mathcal K$.
	For $f_m=f*p_m$, we have
	\[
	D^1(f_m-f)=D^1(f*p_m)-D^1f=(D^1f)*p_m-D^1f,
	\]
	which tends to zero in $A^1$ by Corollary~\ref{cor:examples} applied
	to $D^1f\in A^1$ with $q=1$. Applying \eqref{eq:upper} to the symbol
	$f_m-f$ yields
	\[
	\sup_{1\le q<\infty}\op{T_{f_m}-T_f}
	\le\norm{D^1(f_m-f)}_{A^1}\longrightarrow0.
	\]
Since each $f_m$ is a polynomial, we have $f_m\in\mathcal K_a$.
Moreover,
\[
\sup_{1\le q<\infty}\op{T_{f_m}-T_f}\longrightarrow0,
\]
so the implication (iii)$\Rightarrow$(i) in
Theorem~\ref{thm:uniform-approximation} yields $f\in\mathcal K_a$. In turn,
	Corollary~\ref{cor:compact-fejer} shows that $T_f$ is compact on each
	$A^q$. In contrast to this sufficient derivative condition,
	Theorem~\ref{thm:uniform-approximation} provides a necessary and
	sufficient measure-theoretic condition for uniform Fej\'er convergence.
\end{remark}

\end{document}